\documentclass{amsart}
\usepackage{amsmath,amsthm,amssymb,IMjournal}
\usepackage{mathrsfs}
\usepackage{todonotes}
\usepackage{graphicx}
\usepackage{pgfplots}
\usepackage{hyperref}
\pgfplotsset{compat=1.18}
\usepgfplotslibrary{groupplots}
\newtheorem*{example*}{Hemker Problem:}
\newcommand{\PH}[1]{\textbf{[[#1]]}}

\newcommand{\eps}{\varepsilon}
\newcommand{\bb}{\boldsymbol{b}}
\newcommand{\nn}{\boldsymbol{n}}
\newcommand{\Th}{\mathscr{T}_h}

\newcommand{\dstd}{\delta_K^{\mathrm{std}}}
\newcommand{\dbnd}{\delta_K^{\mathrm{bnd}}}
\newcommand{\dopt}{\delta_K^{\mathrm{opt}}}
\newcommand{\dnn}{\delta_K^{\mathrm{NN}}}
\newcommand{\uS}{u_h^{\mathrm{SUPG}}}
\newcommand{\uT}{u_h^{\mathrm{Tabata}}}
\newcommand{\udiff}{u_K^{\mathrm{diff}}}
\newcommand{\Pe}{\mathrm{Pe}}

\begin{document}

\title{Influence of the neural network architecture on the computation of SUPG stabilization parameters}

\author{
\|Manoj |Prakash|\ORC{\PH{orcid}}}

\thanks
The research has been supported by Charles University project GAUK
No.~240325.
\endthanks


\abstract
   Stabilized finite element methods for convection-dominated problems
   require stabilization parameters whose optimal values are unknown.
   In recent work \cite{KP26,KP26-1} these parameters were computed for
   the SUPG method by a neural network. In this paper we examine how
   the choice of network architecture affects the computed solutions,
   comparing seventeen configurations under an identical training
   protocol on the Hemker problem and a sequence of six unstructured
   triangulations, and measuring the quality of a solution by its
   largest violation of the discrete maximum principle. On the four
   triangulations whose local features lie within the range spanned by
   the training data the architecture is found to be immaterial, seven
   configurations being indistinguishable. On the two lying outside
   that range the configurations differ by four orders of magnitude,
   and the coarsest and the finest triangulation impose opposite
   requirements on the architecture; the configuration used previously
   is the only one of the seventeen that satisfies both.
\endabstract

\keywords
   convection--diffusion equation; SUPG method; stabilization parameter;
   machine learning; neural network architecture; unstructured meshes.
\endkeywords

\subjclass
65N30, 65N12, 68T07
\endsubjclass

\section{Introduction}\label{sec1}

Convection--diffusion equations describe the transport of a quantity by
a flow field together with its diffusive spreading, and they arise in
the modelling of many physical processes. In applications the two
effects are rarely balanced: the convection often dominates
the diffusion by several orders of magnitude. The solutions of such
convection-dominated problems contain layers, and standard Galerkin finite
element discretizations then produce oscillations. Various
stabilized methods have been developed to avoid these oscillations
\cite{RST08,BJK25}. One of the first, and still one
of the most widely used, is the streamline upwind/Petrov--Galerkin
(SUPG) method \cite{HB79,BH82}, which is stable and accurate away
from layers. It contains stabilization parameters, defined on each mesh
cell, which determine how much artificial diffusion is added and
therefore how good the computed solution is. The optimal value of these parameters are unknown.
 
In two recent works the author and P.~Knobloch have therefore proposed
computing the parameters by machine learning, a neural network being
trained to approximate the functional dependence between cheaply
computable local quantities and the optimized parameters, so that the
costly optimization is confined to the training phase. The approach was
introduced in \cite{KP26} and extended in \cite{KP26-1} to unstructured
triangulations and to meshes obtained by anisotropic mesh adaptation.
The present paper is concerned solely with the architecture of the
networks employed there, and for the derivation of the method, the
definition of the local features and a review of the further literature
bearing on it we refer the reader to \cite{KP26,KP26-1}.
 
 
We accordingly compare that architecture with sixteen alternatives,
spanning the width and depth of the encoder, the number of attention
gates, the presence of the auxiliary supervision, the type of dropout
and the activation applied at the output. All configurations are
trained under an identical protocol and evaluated on the Hemker problem
\cite{Hem96}. 

The paper is organized as follows. Section~\ref{sec2} states the model
problem, the SUPG method, the prediction of the stabilization
parameters by a neural network, and the refinement hierarchy and error
measure used throughout. Section~\ref{sec3} describes the seventeen
configurations and the criterion by which they are compared.
Section~\ref{sec4} presents the numerical results, which are discussed
in Section~\ref{sec5} and Section~\ref{sec7} concludes.
 
\section{Problem setting and method}\label{sec2}

\subsection{The model problem}\label{sec2.1}

We consider the steady convection--diffusion problem
\begin{equation}\label{eq:cd}
  -\eps\,\Delta u + \bb\cdot\nabla u = f \ \text{in }\Omega\,,
  \qquad
  u = u_b \ \text{on }\Gamma^D\,,
  \qquad
  \eps\,\frac{\partial u}{\partial\nn} = g \ \text{on }\Gamma^N\,,
\end{equation}
where $\Omega\subset\mathbb{R}^2$ is a bounded domain with polygonal
Lipschitz boundary decomposed into a Dirichlet part $\Gamma^D$ of
positive measure and a Neumann part $\Gamma^N$, and $\nn$ is the
outward unit normal. The diffusivity $\eps>0$ is constant,
$\bb\in W^{1,\infty}(\Omega)^2$ is divergence-free, $f\in L^2(\Omega)$,
$u_b\in H^{1/2}(\Gamma^D)$, $g\in H^{-1/2}(\Gamma^N)$, and the inflow
boundary is contained in $\overline{\Gamma^D}$; problem \eqref{eq:cd}
then has a unique weak solution $u\in H^1(\Omega)$ \cite{GT01}.

In the regime of interest the convection dominates the diffusion by
several orders of magnitude and the solution develops layers, narrow
regions in which $u$ varies abruptly; the accuracy of a discretization
is judged by how faithfully these are reproduced. Of the benchmarks
considered in \cite{KP26-1} we restrict attention to the Hemker problem
\cite{Hem96}, the most demanding of them and the only one for which a
standard sequence of six successively refined triangulations is
available.

\begin{example*}\label{ex:hemker}
Problem \eqref{eq:cd} is considered with
$$
   \Omega = \big((-3,9)\times(-3,3)\big) \setminus
   \{(x,y)\in{\mathbb R}^2\,;\,\,x^2+y^2 \le 1 \}\,,
$$
$\Gamma^N=((-3,9)\times\{-3\})\cup(\{9\}\times[-3,3])\cup((-3,9)\times\{3\})$,
$\Gamma^D=\partial\Omega\setminus\overline{\Gamma^N}$,
$\varepsilon=10^{-4}$, $\bb=(1,0)^\top$, $f=g=0$, and $u_b=0$ on
$\{-3\}\times(-3,3)$, $u_b=1$ on the unit circle.
\end{example*}

The homogeneous datum at the inflow boundary is transported by $\bb$
towards the disc, on which $u=1$ is prescribed, producing an
exponential boundary layer on its upstream side and two interior layers
in the direction of the flow. By the maximum principle the solution
takes values in $[0,1]$ only.

\subsection{The SUPG method and its stabilization parameter}\label{sec2.2}

Let $\Th$ be a triangulation of $\overline\Omega$ into triangles
possessing the usual compatibility properties. With
$W_h = \{v_h\in C(\overline\Omega)\,;\ v_h|_K\in P_1(K)\ \forall\,
K\in\Th\}$, $V_h = \{v_h\in W_h\,;\ v_h = 0$ on $\Gamma^D\}$ and
$u_{bh}\in W_h$ whose trace on $\Gamma^D$ approximates $u_b$, the SUPG
discretization \cite{HB79,BH82} of \eqref{eq:cd} reads: find
$u_h\in W_h$ with $u_h = u_{bh}$ on $\Gamma^D$ such that
\begin{multline}\label{eq:supg}
  \eps\,(\nabla u_h,\nabla v_h) + (\bb\cdot\nabla u_h, v_h)
  + \sum_{K\in\Th}\delta_K\,
    \bigl(-\eps\,\Delta u_h + \bb\cdot\nabla u_h - f,\
          \bb\cdot\nabla v_h\bigr)_K \\
  = (f,v_h) + \langle g,v_h\rangle_{\Gamma^N}
  \qquad \forall\, v_h\in V_h\,,
\end{multline}
where the stabilization parameter $\delta_K\ge 0$ is constant on each
cell and governs the artificial diffusion added in the streamline
direction, and hence the quality of $u_h$. A standard choice
\cite{RST08} is
\begin{equation}\label{eq:dstd}
  \dstd = \frac{h_K^{\parallel}}{2\,\|\bb\|_{0,\infty,K}}
          \left(\coth \Pe_K - \frac{1}{\Pe_K}\right)\,,
  \qquad
  \Pe_K = \frac{h_K^{\parallel}\,\|\bb\|_{0,\infty,K}}{2\,\eps}\,,
\end{equation}
with $h_K^{\parallel}$ the diameter of $K$ in the direction of $\bb$ at
its barycentre and $\Pe_K$ the local P\'eclet number; along outflow
Dirichlet boundaries an improved choice $\dbnd$ is available
\cite{Kno09b}. Neither is optimal in general, and an a posteriori
optimization approach \cite{JKS11} instead determines cellwise
parameters $\dopt$ by minimizing a functional measuring the distance of
$u_h$ to an accurate approximation satisfying the discrete maximum
principle. This optimization is expensive and is carried out in the
training phase only \cite{KP26,KP26-1}.

\subsection{Prediction of the stabilization parameter}\label{sec2.3}

The parameters $\dopt$ are approximated by neural networks taking
cheaply computable local quantities as input \cite{KP26,KP26-1}. Two
finite element solutions are computed in advance: the SUPG solution
$\uS$ with the standard parameter \eqref{eq:dstd}, and the solution
$\uT$ of the Tabata upwind scheme, which satisfies the discrete maximum
principle. Writing $\Delta_K=\bigcup\{\widetilde K\in\Th\,;\
\widetilde K\cap K\neq\emptyset\}$ and
$\udiff=\max_{\overline\Omega}\uT-\min_{\overline\Omega}\uT$, interior
cells use the ansatz
\begin{equation}\label{eq:xiint}
  \dopt = \dstd\;
  \xi^{\mathrm{int}}\!\left(
    \frac{h_K^{\perp}}{h_K^{\parallel}},\;
    \frac{h_K^{\parallel}\,\|\nabla \uS\|_{L^\infty(K)}}{\udiff},\;
    \frac{\|\uS-\uT\|_{L^\infty(\Delta_K)}}{\udiff}
  \right),
\end{equation}
$h_K^{\perp}$ being the diameter of $K$ orthogonal to $\bb$ and $\xi^{\mathrm{int}}\colon\mathbb{R}^3\to\mathbb{R}$ is a nonlinear mapping approximated by neural network. Cells
meeting the outflow boundary use an analogous ansatz based on $\dbnd$
with one further feature. The two mappings are realized as networks
with three and four inputs, identical apart from the input dimension;
their output $\dnn$ replaces $\delta_K$ in \eqref{eq:supg}.

We call the architecture of \cite{KP26-1} the baseline and denote it
\texttt{W256-D1-G2A}. An encoder maps the feature vector into
$\mathbb{R}^{256}$ by a fully connected layer followed by layer
normalization, a ReLU activation and an adaptive dropout layer whose
rate is determined from the standard deviation of each feature. The
encoded vector passes through two sequential attention gates, each a
bottleneck network $256\to 64\to 256$ with SiLU and sigmoid
activations, which rescale the encoded features multiplicatively by a
factor in $(0,1)$. A main output head of shape $256\to 128\to 1$ with
sigmoid activation produces the prediction, and an auxiliary head of
identical shape supplies a second supervisory signal during training.
The training loss
is a weighted combination of the Huber loss on the main output and the
squared error on the auxiliary output, with weights $0.7$ and $0.3$ respectively.
Weights are initialized by Kaiming normal initialization with negative
slope $0.1$. Training uses AdamW with learning rate $10^{-3}$, weight
decay $10^{-5}$, a cosine annealing schedule with initial restart
period $T_0=50$ and multiplier $T_{\mathrm{mult}}=2$, base dropout rate
$0.2$ and gradient norm clipping at $1.0$, on an $80:20$
training--validation split, and stops once the validation loss fails to
improve by $10^{-5}$ over $50$ consecutive epochs, and in any case
after $3000$ epochs.

\subsection{The refinement hierarchy}\label{sec2.4}

The Hemker problem is discretized on a sequence of six unstructured
triangulations. The coarsest, level $\ell=0$, is a Delaunay
triangulation with $743$ cells generated with Gmsh \cite{GR09}; levels
$\ell=1,\dots,5$ are obtained by successive red refinement, the
vertices near the circular part of the boundary being adjusted to the
exact geometry after each step.

None of these triangulations was used in training, so every error
reported below is obtained out of sample. The six levels differ,
however, in the extent to which the local quantities entering
\eqref{eq:xiint} fall within the range represented in the training
data. Table~\ref{tab:refinement} reports the proportion of cells at
which the feature $\|\uS-\uT\|_{L^\infty(\Delta_K)}/\udiff$ lies
outside the interval spanned by that data. On levels $1$ to $4$ it
vanishes; on levels $0$ and $5$ it is $51.0\,\%$ and $64.9\,\%$, so
that on more than half of the cells the network must extrapolate. We
call the former four levels \emph{in range} and the latter two
\emph{out of range}.

\begin{table}[ht]
\centering
\caption{The six refinement levels for the Hemker problem: number of
mesh cells, and the proportion of cells at which the feature
$\|\uS-\uT\|_{L^\infty(\Delta_K)}/\udiff$
lies outside the range spanned by the training data.}
\label{tab:refinement}
\begin{tabular}{lcccccc}
\hline
$\ell$ & 0 & 1 & 2 & 3 & 4 & 5 \\
\hline
$\operatorname{card}\Th$
  & $743$ & $2\,972$ & $11\,888$ & $47\,552$ & $190\,208$ & $760\,832$ \\
cells out of range
  & $51.0\,\%$ & $0$ & $0$ & $0$ & $0$ & $64.9\,\%$ \\
\hline
\end{tabular}
\end{table}

\subsection{Error measure}\label{sec2.5}

By the maximum principle the exact solution satisfies $0\le u\le 1$,
whereas SUPG solutions exhibit undershoots and overshoots in the layer
regions. For a configuration $A$ and a level $\ell$ we report their
magnitude,
\begin{equation}\label{eq:error}
  e_\ell(A) = \max\Bigl\{\,-\min_{\overline\Omega} u_h^{(A,\ell)},\
      \max_{\overline\Omega} u_h^{(A,\ell)} - 1 \,\Bigr\}\,,
\end{equation}
where $u_h^{(A,\ell)}$ is the SUPG solution on the triangulation of
level $\ell$ with the parameters predicted by configuration $A$, the
extrema being evaluated at the vertices of $\Th$. No reference solution
enters \eqref{eq:error}: the violated bounds are those satisfied by $u$
for analytical reasons, so that $e_\ell(A)=0$ is attainable in
principle and is attained by discretizations respecting the discrete
maximum principle.
\section{Ablation design}\label{sec3}

\subsection{Configuration families}\label{sec3.1}

We compare seventeen architectures, all retaining the overall structure
of Section~\ref{sec2.3}: an encoder mapping the feature vector to a
hidden representation, optionally followed by attention gates, and a
main output head of shape $\,\cdot\,\to 128\to 1$. They differ only in
the encoder width and depth, in the number of attention gates, in the
presence of the auxiliary output head, in the type of dropout, and in
the activation at the output heads. All layers are fully connected, and
the ``Layers'' column of Table~\ref{tab:configs} counts those of the
encoder. Any property not listed there coincides with that of the
baseline.

The seventeen configurations are grouped into families, each isolating
a single factor.

\begin{itemize}
\item[(A)] \emph{Width.}
  \texttt{W16-D1} through \texttt{W512-D1}: six ungated networks of
  depth one and increasing width. Tests whether accuracy is limited by
  the capacity of the encoder.
\item[(B)] \emph{Depth at fixed width.}
  \texttt{W64-D1}, \texttt{W64-D2}, \texttt{W64-D3} and
  \texttt{W128-D1}, \texttt{W128-D2}. Tests whether additional encoder
  layers compensate for limited width.
\item[(C)] \emph{Tapering.}
  \texttt{W128:64-D2} against \texttt{W128-D2} and \texttt{W64-D2}.
  Tests whether a decreasing width profile differs from a uniform one.
\item[(D)] \emph{Dropout.}
  \texttt{W128-D2} against \texttt{W128-D2-pD}, which are identical
  apart from the absence and presence of dropout at the base rate.
\item[(E)] \emph{Gating at fixed width and depth.}
  \texttt{W128-D2}, \texttt{W128-D2-G1} and \texttt{W128-D2-G2A}:
  no gate, one gate, and the full gated configuration with auxiliary
  head and adaptive dropout.
\item[(F)] \emph{Gating combined with depth.}
  \texttt{W128-D1-G3A}, \texttt{W128-D2-G2A}, \texttt{W128-D3-G2A}.
  Tests whether the gated construction behaves differently as encoder
  layers are added.
\item[(G)] \emph{Output activation.}
  \texttt{W128-D1-G3A} against \texttt{W128-D1-G3A-L}, differing only
  in the sigmoid or linear activation at the main output.
\item[(H)] \emph{Baseline.}
  \texttt{W256-D1-G2A}, the previously used architecture. It differs
  from the ungated configuration of the same width and depth in three
  respects simultaneously -- gating, auxiliary supervision and adaptive
  dropout -- and is therefore treated as a reference point rather than
  as a controlled variation.
\end{itemize}

\begin{table}[ht]
\centering
\caption{The seventeen architectures.}
\label{tab:configs}
{\footnotesize
\begin{tabular}{llccccccl}
\hline
Name & Fam. & Layers & Width & Gates & Aux & Dropout & Output act.\\
\hline
\texttt{W256-D1-G2A}   & H   & 1 & 256    & 2 & yes & adaptive & sigmoid \\
\texttt{W16-D1}        & A   & 1 & 16     & 0 & no  & none     & linear  \\
\texttt{W32-D1}        & A   & 1 & 32     & 0 & no  & none     & linear  \\
\texttt{W64-D1}        & A,B & 1 & 64     & 0 & no  & none     & linear  \\
\texttt{W128-D1}       & A,B & 1 & 128    & 0 & no  & none     & linear  \\
\texttt{W256-D1}       & A   & 1 & 256    & 0 & no  & none     & linear  \\
\texttt{W512-D1}       & A   & 1 & 512    & 0 & no  & none     & linear  \\
\texttt{W64-D2}        & B,C & 2 & 64     & 0 & no  & none     & linear  \\
\texttt{W64-D3}        & B   & 3 & 64     & 0 & no  & none     & linear  \\
\texttt{W128:64-D2}    & C   & 2 & 128,64 & 0 & no  & none     & linear  \\
\texttt{W128-D2}       & B--E& 2 & 128    & 0 & no  & none     & linear  \\
\texttt{W128-D2-pD}    & D   & 2 & 128    & 0 & no  & plain    & linear  \\
\texttt{W128-D2-G1}    & E   & 2 & 128    & 1 & no  & none     & linear  \\
\texttt{W128-D2-G2A}   & E,F & 2 & 128    & 2 & yes & adaptive & sigmoid \\
\texttt{W128-D3-G2A}   & F   & 3 & 128    & 2 & yes & adaptive & sigmoid \\
\texttt{W128-D1-G3A}   & F,G & 1 & 128    & 3 & yes & adaptive & sigmoid \\
\texttt{W128-D1-G3A-L} & G   & 1 & 128    & 3 & yes & adaptive & linear  \\
\hline
\end{tabular}}
\end{table}

\subsection{Training and evaluation}\label{sec3.2}

Apart from the architecture every element of the experiment was held
fixed: all configurations were trained on the same data with the same
feature maps \eqref{eq:xiint}, optimizer, schedule, clipping and
stopping criterion, and evaluated on the same triangulations with the
same error measure. One exception must be recorded. In configurations without an auxiliary head the auxiliary term is absent and the objective reduces to the Huber loss on the main output alone, without rescaling of the remaining term; these therefore differ from the
baseline in the training objective as well as in the architecture, and
the two effects cannot be separated.

Each configuration was trained five times, from the seeds
$1000,\dots,1004$, and each resulting network was applied without
retraining to all six triangulations, so that the refinement level is
an evaluation parameter and not a training parameter. The
stabilization parameter used on a given cell is the arithmetic mean of
the five predictions obtained there, and \eqref{eq:supg} is solved once
with the resulting field; every error reported below is thus that of a
five-member ensemble.

We compare configurations by their largest violation of the maximum
principle over the whole hierarchy,
\begin{equation}\label{eq:worstcase}
  E(A) \;=\; \max_{0\le\ell\le 5} e_\ell(A)\,,
\end{equation}
and call a configuration \emph{unreliable at level $\ell$} when
$e_\ell(A) > 10^{-3}$. The threshold serves only to summarize the
results and no conclusion depends on its precise value.

The finite element computations were performed with an in-house code in
C implementing \eqref{eq:supg} with $P_1$ elements together with the
Tabata upwind scheme, the linear systems being solved with UMFPACK
\cite{davis2004umfpack}; the networks were implemented in PyTorch
2.9.1 \cite{paszke2019pytorch} and trained with the hyperparameters of
Section~\ref{sec2.3}.
\section{Numerical results}\label{sec4}

Throughout, $e_\ell(A)$ denotes the error measure of
Section~\ref{sec2.5} for configuration $A$ at level $\ell$, obtained
from the five-member ensemble of Section~\ref{sec3.2}, and $E(A)$ is
the worst-case quantity \eqref{eq:worstcase}; we write
$E_{\mathrm{in}}(A) = \max_{1\le\ell\le 4} e_\ell(A)$ for the maximum
restricted to the four levels within the training range.

\subsection{The error floor}\label{sec4.1}

At most levels the error is essentially independent of the
architecture. Within the training range seven of the seventeen
configurations attain $E_{\mathrm{in}}$ between $4.6\cdot 10^{-5}$ and
$5.5\cdot 10^{-5}$ --- the baseline, the plain networks
\texttt{W16-D1}, \texttt{W128-D1} and \texttt{W256-D1}, the gated
\texttt{W128-D1-G3A}, and \texttt{W128-D2-G1} and \texttt{W128-D2-pD}
--- differing by less than a factor of $1.2$; the largest of the seven
is that of the baseline.

The two levels outside the training range separate them.
Table~\ref{tab:worstcase} lists $E$ and $E_{\mathrm{in}}$ for all
seventeen. The baseline attains $E = 5.5\cdot 10^{-5}$, unchanged from
its in-range value, whereas the next best configuration,
\texttt{W256-D1}, attains $1.75\cdot 10^{-3}$; the baseline thus
improves on the whole remaining field by a factor of at least $32$, and
is the only configuration whose error remains below $10^{-4}$ at every
level.
 
\begin{table}[ht]
\centering
\caption{Worst-case error $E$ over all six levels, worst-case error
$E_{\mathrm{in}}$ over the four levels within the training range, their
ratio, and the number of parameters $P$. The first row gives the
corresponding values for the SUPG method with the standard
stabilization parameters, for reference. Configurations are ordered by
$E$.}
\label{tab:worstcase}
{\footnotesize
\begin{tabular}{lcccc}
\hline
Configuration & $E$ & $E_{\mathrm{in}}$ & $E/E_{\mathrm{in}}$ & $P$ \\
\hline
standard parameters \eqref{eq:dstd} and $\dbnd$
                       & $1.69\cdot 10^{-1}$ & $1.63\cdot 10^{-1}$ & $1.04$ & --- \\
\hline
\texttt{W256-D1-G2A}   & $5.5\cdot10^{-5}$  & $5.5\cdot10^{-5}$  & $1.0$ & 133\,762 \\
\texttt{W256-D1}       & $1.75\cdot10^{-3}$ & $4.6\cdot10^{-5}$  & $38$  & 67\,586 \\
\texttt{W128-D1-G3A}   & $2.23\cdot10^{-3}$ & $4.8\cdot10^{-5}$  & $47$  & 59\,106 \\
\texttt{W128-D2-pD}    & $2.32\cdot10^{-3}$ & $4.9\cdot10^{-5}$  & $47$  & 50\,818 \\
\texttt{W128-D2-G1}    & $3.69\cdot10^{-3}$ & $5.0\cdot10^{-5}$  & $74$  & 59\,170 \\
\texttt{W128-D2}       & $4.30\cdot10^{-3}$ & $2.14\cdot10^{-4}$ & $20$  & 50\,818 \\
\texttt{W128-D1-G3A-L} & $4.97\cdot10^{-3}$ & $4.97\cdot10^{-3}$ & $1.0$ & 59\,106 \\
\texttt{W128-D1}       & $3.89\cdot10^{-2}$ & $4.8\cdot10^{-5}$  & $809$ & 34\,050 \\
\texttt{W64-D1}        & $5.17\cdot10^{-2}$ & $5.61\cdot10^{-3}$ & $9.2$ & 17\,282 \\
\texttt{W128-D3-G2A}   & $6.57\cdot10^{-2}$ & $3.14\cdot10^{-3}$ & $21$  & 84\,290 \\
\texttt{W32-D1}        & $7.08\cdot10^{-2}$ & $7.08\cdot10^{-2}$ & $1.0$ & 8\,898 \\
\texttt{W128:64-D2}    & $7.55\cdot10^{-2}$ & $1.08\cdot10^{-2}$ & $7.0$ & 26\,050 \\
\texttt{W128-D2-G2A}   & $1.20\cdot10^{-1}$ & $1.20\cdot10^{-1}$ & $1.0$ & 67\,522 \\
\texttt{W64-D2}        & $6.77\cdot10^{-1}$ & $6.77\cdot10^{-1}$ & $1.0$ & 21\,570 \\
\texttt{W512-D1}       & $6.94\cdot10^{-1}$ & $9.19\cdot10^{-3}$ & $75$  & 134\,658 \\
\texttt{W64-D3}        & $7.08\cdot10^{-1}$ & $1.64\cdot10^{-1}$ & $4.3$ & 25\,858 \\
\texttt{W16-D1}        & $1.26$             & $4.9\cdot10^{-5}$  & $2.6\cdot10^{4}$ & 4\,706 \\
\hline
\end{tabular}}
\end{table}

\begin{table}[ht]
\centering
\caption{Violation of the maximum principle $e_\ell(A)$, in units of
$10^{-5}$, for every configuration at every refinement level, ordered
by $E$. Levels $0$ and $5$ lie outside the training range. Entries
exceeding the threshold $10^{-3}$ of Section~3.2, that is $100$ in
these units, are set in bold.}
\label{tab:full}
\begin{tabular}{lcccccc}
\hline
Configuration & $\ell=0$ & $1$ & $2$ & $3$ & $4$ & $5$ \\
\hline
\texttt{W256-D1-G2A}   & 4.6 & 5.5 & 4.6 & 5.0 & 4.4 & 4.4 \\
\texttt{W256-D1}       & \textbf{175} & 1.5 & 2.6 & 4.6 & 4.6 & 4.9 \\
\texttt{W128-D1-G3A}   & 4.5 & 1.3 & 2.5 & 4.7 & 4.8 & \textbf{223} \\
\texttt{W128-D2-pD}    & 31.2 & 1.6 & 2.6 & 4.9 & 4.9 & \textbf{232} \\
\texttt{W128-D2-G1}    & 22.2 & 1.7 & 2.2 & 5.0 & 4.9 & \textbf{369} \\
\texttt{W128-D2}       & 1.6 & 3.2 & 2.7 & 4.8 & 21.4 & \textbf{430} \\
\texttt{W128-D1-G3A-L} & 2.5 & 1.6 & \textbf{497} & 4.8 & 4.9 & \textbf{217} \\
\texttt{W128-D1}       & \textbf{3885} & 1.4 & 2.1 & 4.0 & 4.8 & 10.8 \\
\texttt{W64-D1}        & \textbf{5173} & 2.8 & \textbf{561} & 3.1 & 4.9 & 6.4 \\
\texttt{W128-D3-G2A}   & 45.1 & \textbf{314} & 4.3 & 3.7 & 4.9 & \textbf{6570} \\
\texttt{W32-D1}        & 4.1 & 2.4 & \textbf{7081} & 4.9 & 4.9 & 7.7 \\
\texttt{W128:64-D2}    & \textbf{7549} & 1.2 & 3.8 & \textbf{1082} & \textbf{125} & \textbf{228} \\
\texttt{W128-D2-G2A}   & 3.8 & 2.5 & \textbf{11964} & 4.9 & \textbf{151} & \textbf{221} \\
\texttt{W64-D2}        & \textbf{170} & 1.0 & \textbf{67714} & 4.7 & 4.8 & \textbf{25581} \\
\texttt{W512-D1}       & \textbf{69369} & \textbf{919} & 3.4 & 4.6 & 4.6 & \textbf{1044} \\
\texttt{W64-D3}        & 3.0 & 1.8 & \textbf{16447} & \textbf{12056} & \textbf{1298} & \textbf{70765} \\
\texttt{W16-D1}        & \textbf{170} & 3.2 & 4.3 & 4.9 & 4.9 & \textbf{126313} \\
\hline
\end{tabular}
\end{table} 
\subsection{Width}\label{sec4.2}

The plain networks of depth one isolate the effect of encoder width.
Their worst-case errors are $1.26$, $7.08\cdot 10^{-2}$,
$5.17\cdot 10^{-2}$, $3.89\cdot 10^{-2}$, $1.75\cdot 10^{-3}$ and
$6.94\cdot 10^{-1}$ for the widths $16$ to $512$. The dependence is not
monotone: the error decreases by nearly three orders of magnitude
between widths $16$ and $256$ and increases by almost as much at width
$512$, which performs worse than every plain network except
\texttt{W16-D1}; within the training range the same non-monotonicity is
present in weaker form. The width $256$ is thus the best plain choice,
and it is the width used by the baseline. Its failure at width $512$ is
not an artefact of the optimization: the five training runs reached
validation losses agreeing to within $0.1\,\%$, at the same epoch to
within three, so the configuration converges reproducibly to a poor
predictor rather than failing intermittently.

\subsection{Depth}\label{sec4.3}

The effect of adding encoder layers depends on the width. At width $64$
it is unambiguously unfavourable, the worst-case error rising from
$5.17\cdot 10^{-2}$ at depth one to $6.77\cdot 10^{-1}$ and
$7.08\cdot 10^{-1}$ at depths two and three; the tapered
\texttt{W128:64-D2} attains $7.55\cdot 10^{-2}$ and lies between the
uniform depth-two networks of widths $64$ and $128$. At width $128$ the
worst-case error instead falls, from $3.89\cdot 10^{-2}$ to
$4.30\cdot 10^{-3}$, but the two configurations fail at opposite ends
of the hierarchy: the depth-one network attains its worst value at
level~$0$ and only $1.08\cdot 10^{-4}$ at level~$5$, the depth-two
network $1.6\cdot 10^{-5}$ at level~$0$ and its worst value at
level~$5$. The second encoder layer exchanges a failure on the coarsest
triangulation for one on the finest.

The gated configurations behave in the opposite manner with respect to
depth: \texttt{W128-D1-G3A} attains $2.23\cdot 10^{-3}$, the smallest
worst-case error of all configurations of width $128$, whereas
\texttt{W128-D2-G2A} and \texttt{W128-D3-G2A} attain
$1.20\cdot 10^{-1}$ and $6.57\cdot 10^{-2}$, both worse by more than an
order of magnitude than the ungated network of equal width and depth.
Adding three attention gates to \texttt{W128-D1} produces the same
exchange as adding a second encoder layer, repairing level~$0$ to
$4.5\cdot 10^{-5}$ and introducing a failure of $2.23\cdot 10^{-3}$ at
level~$5$. At width $128$ no configuration tested is satisfactory at
both extremes.

\subsection{Capacity-matched comparison of the components}\label{sec4.4}

Holding width and depth fixed, two comparisons are available. At width
$256$ and depth one the plain \texttt{W256-D1} attains
$1.75\cdot 10^{-3}$ and the baseline, which adds two attention gates,
an auxiliary head and adaptive dropout, attains $5.5\cdot 10^{-5}$: a
reduction by a factor of $32$. At width $128$ and depth one the plain
\texttt{W128-D1} attains $3.89\cdot 10^{-2}$ and \texttt{W128-D1-G3A}
attains $2.23\cdot 10^{-3}$, a factor of $17$. The two widths are
independent, the effect has the same sign in both, and since encoder
width and depth are held fixed the reduction cannot be explained by
capacity. Within the training range neither comparison shows any effect
at all: the entire difference lies at the two levels outside it. The
contributions of the individual components are taken up in
Section~\ref{sec5.4}.

\subsection{Structure of the failures}\label{sec4.5}

Table~\ref{tab:full} gives $e_\ell(A)$ for every configuration at every
level. Calling a configuration \emph{unreliable at level $\ell$} when
$e_\ell > 10^{-3}$, the numbers of unreliable configurations at the six
levels are $7, 2, 6, 2, 3, 12$ out of $17$. The two out-of-range levels are
the least favourable, and the more severely extrapolated is the worse:
level~$5$, where $64.9\,\%$ of the cells are out of range, fails for
twelve configurations against seven at level~$0$, where the proportion
is $51.0\,\%$. Level~$2$, however, fails for six configurations
although no cell of that triangulation lies outside the training range,
so its failures are not caused by extrapolation. They are associated
with width: four of the five configurations of width at most $64$ are
unreliable there, against two of the twelve of width at least $128$.
The exception is \texttt{W16-D1}, which attains $4.3\cdot 10^{-5}$ at
level~$2$ and is reliable at levels $1$ to $4$.

The two out-of-range levels behave in opposite ways. Of the six
configurations possessing attention gates, all six are reliable at
level~$0$ and only one at level~$5$; of the six plain networks of depth
one, one is reliable at level~$0$ and four at level~$5$; and of the
five plain configurations of depth two or three, three survive
level~$0$ and none survives level~$5$. Only two configurations are
reliable at both extremes, the baseline and \texttt{W32-D1}, the latter
failing at level~$2$.

The failures at level~$5$ are not distributed arbitrarily. Seven
configurations attain values between $2.17\cdot 10^{-3}$ and
$4.30\cdot 10^{-3}$, a band spanning a factor of two, although they
differ in depth, in the number of gates, in the presence of an
auxiliary head, in the type of dropout and in the output activation.
What they have in common is an encoder of width $128$ carrying some
additional structure; they are precisely the seven such configurations
of Table~\ref{tab:configs}. The one configuration of that width
carrying none, \texttt{W128-D1}, attains $1.08\cdot 10^{-4}$ at the
same level, and the one remaining, \texttt{W128-D3-G2A}, lies well
above the band at $6.57\cdot 10^{-2}$.

Using the values in Table~\ref{tab:full}, the same comparison can be made at the two widths for which a gated network of depth one and a plain network were tested.The gates fix the coarsest triangulation failure at both widths by a factor of $860$ at width $128$ (\texttt{W128-D1} versus \texttt{W128-D1-G3A}) and $38$ at width $256$ (\texttt{W256-D1} versus baseline); the widths differ in what the repair costs on the finest. At width 128 it costs a factor of 21, taking the error into the band above, whereas at width 256 the error falls slightly. Width 256 is thus the smaller of the two widths at which the gated construction is obtained without the penalty it incurs at width 128.


\subsection{Cost}\label{sec4.6}

The parameter counts are listed in Table~\ref{tab:worstcase}. The
baseline exceeds the plain network of the same width and depth by a
factor of $2.0$, and is essentially the same size as the widest plain
network tested, \texttt{W512-D1}. Its parameters are divided almost
equally between the two attention gates, which account for $49.5\,\%$,
and the two output heads, which account for $49.4\,\%$; the encoder
itself contributes $1.1\,\%$. Since the auxiliary head is used only
during training, the count evaluated when the network is applied is
$100\,737$, or $1.49$ times that of the plain network.

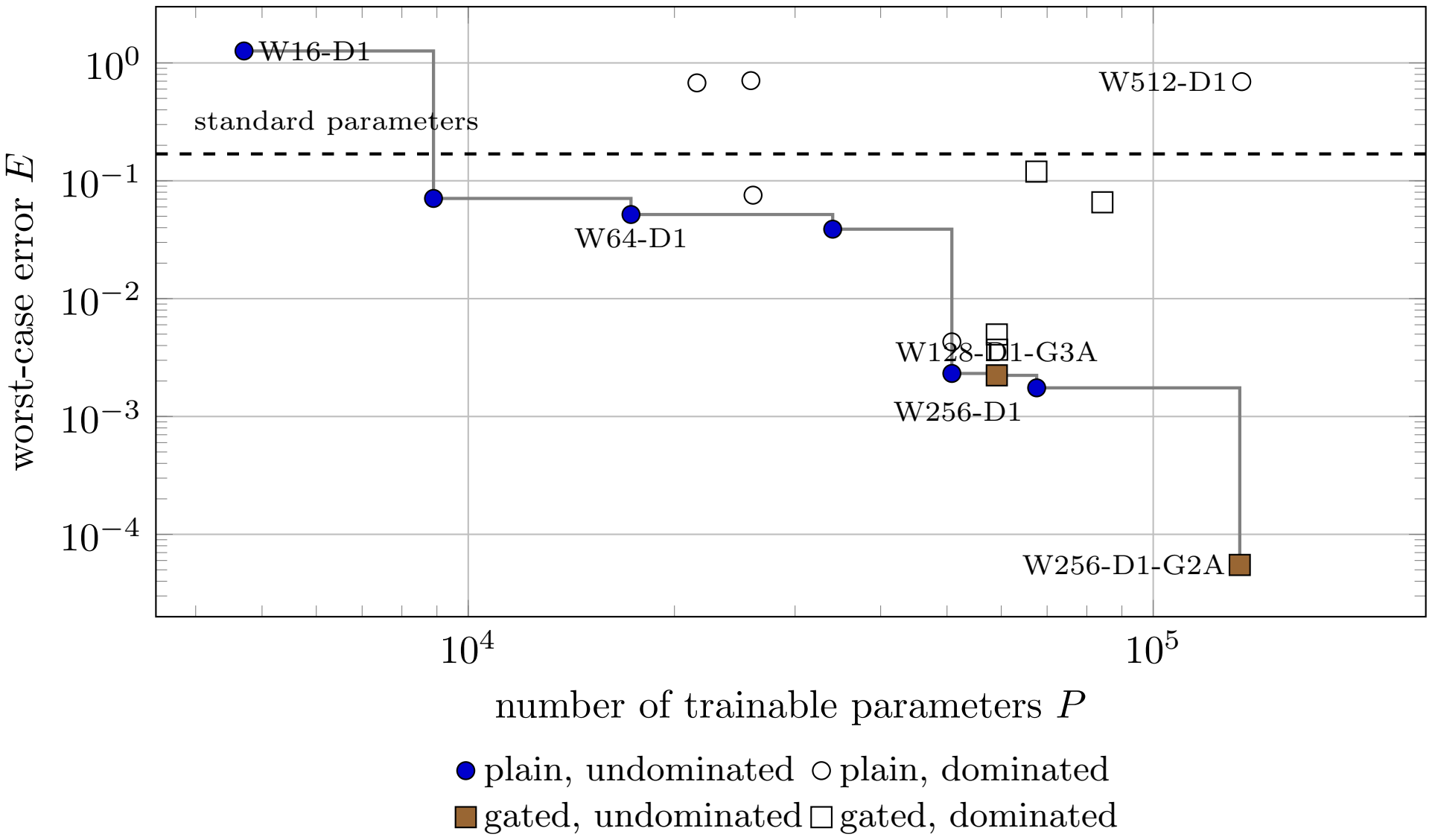
\begin{figure}[ht]
\centering
\begin{tikzpicture}
\begin{axis}[
    width=\textwidth,
    height=7cm,
    xlabel={number of trainable parameters $P$},
    ylabel={worst-case error $E$},
    xmode=log, ymode=log,
    log basis x={10}, log basis y={10},
    xmin=3500, xmax=250000,
    ymin=2e-5, ymax=3,
    grid=major,
    legend style={
        at={(0.5,-0.20)}, anchor=north, legend columns=2,
        font=\small, draw=none
    },
    legend cell align=left,
]

\addplot[gray, thick, forget plot, mark=none] coordinates {
(4706,1.263133) (8898,1.263133)
(8898,0.070807) (17282,0.070807)
(17282,0.051734) (34050,0.051734)
(34050,0.038851) (50818,0.038851)
(50818,0.002318) (59106,0.002318)
(59106,0.002234) (67586,0.002234)
(67586,0.001750) (133762,0.001750)
(133762,0.000055)
};

\addplot[dashed, thick, forget plot, mark=none]
    coordinates {(3500,0.169) (250000,0.169)};
\node[anchor=south west, font=\scriptsize]
    at (axis cs:3800,0.185) {standard parameters};

\addplot+[only marks, mark=*, mark size=2.2pt, black] coordinates {
(4706,  1.263133)
(8898,  0.070807)
(17282, 0.051734)
(34050, 0.038851)
(50818, 0.002318)
(67586, 0.001750)
};
\addlegendentry{plain, undominated}

\addplot+[only marks, mark=o, mark size=2.2pt, black] coordinates {
(21570, 0.677136)
(25858, 0.707648)
(26050, 0.075491)
(50818, 0.004296)
(134658,0.693686)
};
\addlegendentry{plain, dominated}

\addplot+[only marks, mark=square*, mark size=2.6pt, black] coordinates {
(59106, 0.002234)
(133762,0.000055)
};
\addlegendentry{gated, undominated}

\addplot+[only marks, mark=square, mark size=2.6pt, black] coordinates {
(59106, 0.004967)
(59170, 0.003688)
(67522, 0.119635)
(84290, 0.065699)
};
\addlegendentry{gated, dominated}

\node[anchor=west,       font=\scriptsize] at (axis cs:4706,  1.263133) {W16-D1};
\node[anchor=north,      font=\scriptsize] at (axis cs:17282, 0.051734) {W64-D1};
\node[anchor=east,       font=\scriptsize] at (axis cs:134658,0.693686) {W512-D1};
\node[anchor=south,      font=\scriptsize] at (axis cs:59106, 0.002234) {W128-D1-G3A};
\node[anchor=north east, font=\scriptsize] at (axis cs:67586, 0.001750) {W256-D1};
\node[anchor=east,       font=\scriptsize] at (axis cs:133762,0.000055) {W256-D1-G2A};

\end{axis}
\end{tikzpicture}
\caption{Worst-case error against the number of trainable parameters.
Circles denote configurations without attention gates and squares those
with at least one; filled symbols mark the eight undominated
configurations, joined by the staircase. \texttt{W512-D1} and the
baseline are of almost the same size and lie four orders of magnitude
apart. The dashed line is the worst-case error of the SUPG method with
the standard stabilization parameters \eqref{eq:dstd}.}
\label{fig:pareto}
\end{figure}

Figure~\ref{fig:pareto} shows the worst-case error against the number of parameters. A configuration is said to be \emph{dominated} if some other configuration
is at least as accurate and has no more parameters, the other being then preferable in both respects. Nine of the seventeen configurations are dominated.The remaining eight are
 \texttt{W16-D1}, \texttt{W32-D1},
\texttt{W64-D1}, \texttt{W128-D1}, \texttt{W128-D2-pD},
\texttt{W128-D1-G3A}, \texttt{W256-D1} and the baseline, along which
the worst-case error falls from $1.26$ to $5.5\cdot 10^{-5}$ as the
parameter count rises from $4\,706$ to $133\,762$. Only one
configuration lies between \texttt{W256-D1} and the baseline,
\texttt{W128-D3-G2A}, which is larger than \texttt{W256-D1} and less
accurate.
 
\subsection{Larger networks with the same components}
\label{sec4.7}

Together with \texttt{W512-D1}, the baseline is one of the two largest configurations of Table~\ref{tab:configs}, which raises the question whether its advantage follows from its size rather than from its components. To separate the two, the components were added to the widest encoder tested, giving \texttt{W512-D1-G2A}: width $512$, depth one, two attention gates, auxiliary supervision and adaptive dropout, with $529\,666$ parameters, four times as many as the baseline. It was trained and evaluated exactly as in Section~\ref{sec3.2}.

\begin{table}[h!]
\centering
\caption{Violation of the maximum principle, in units of $10^{-5}$, for
the plain and the gated networks of depth one at widths $256$ and
$512$. Entries exceeding the threshold $10^{-3}$, that is $100$ in
these units, are set in bold.}
\label{tab:w512}
{\footnotesize
\begin{tabular}{lccccccc}
\hline
Configuration & $P$ & $\ell=0$ & $1$ & $2$ & $3$ & $4$ & $5$ \\
\hline
\texttt{W256-D1}     & $34\,561$  & \textbf{175} & 1.5 & 2.6 & 4.6 & 4.6 & 4.9 \\
\texttt{W256-D1-G2A} & $133\,762$ & 4.6 & 5.5 & 4.6 & 5.0 & 4.4 & 4.4 \\
\texttt{W512-D1}     & $134\,657$ & \textbf{69369} & \textbf{919} & 3.4 & 4.6 & 4.6 & \textbf{1044} \\
\texttt{W512-D1-G2A} & $529\,666$ & \textbf{1467} & 10.9 & 8.9 & 1.0 & 3.6 & 43.5 \\
\hline
\end{tabular}}
\end{table}

The components improve the width-$512$ network at every level outside
the training range, and at its worst level by a factor of $47$, from
$6.94\cdot 10^{-1}$ to $1.47\cdot 10^{-2}$. This is a third
capacity-matched comparison to set beside those of
Section~\ref{sec4.4}, and the factor is the largest of the three:
$17$ at width $128$, $32$ at width $256$, $47$ at width $512$.
Moreover the penalty that the gates incur at level~$5$ at width $128$
does not appear here either; at width $512$ they improve that level by
a factor of $24$.

The enlarged network nevertheless does not approach the baseline. Its
worst-case error exceeds the baseline's by a factor of $267$, and
exceeds that of the plain network \texttt{W256-D1}, which has fifteen
times fewer parameters, by a factor of $8.4$. The advantage of the
baseline is therefore not a consequence of its parameter count: at four
times that count, carrying the same components, the worst-case error is
more than two orders of magnitude larger. A single further
configuration cannot exclude the possibility that some larger network
performs better, but it shows that size alone does not account for the
ranking of Table~\ref{tab:worstcase}.
\section{Discussion}\label{sec5}

\subsection{What the experiments establish}\label{sec5.1}

Two findings emerge. The first concerns the levels inside the training
range and is favourable to the approach rather than to any particular
architecture: seven configurations attain an in-range worst-case error
agreeing to within a factor of $1.2$, and since this common value is
imposed by the SUPG discretization and not by the predictor, they
exhaust what the method can deliver on such meshes. They span widths
from $16$ to $256$, depths one and two, and gated as well as plain
networks, the smallest having $4706$ parameters against the $133\,762$
of the baseline and possessing neither attention gates, nor auxiliary
supervision, nor dropout. A suitable architecture need not therefore be
a large or a complicated one, but among suitable architectures the
in-range results provide no basis for a choice, and the baseline, whose
value is the largest of the seven, would not have been preferred had
the selection been made on that evidence alone.

The second finding is that the levels outside the training range do
separate the seven, and that they impose opposite requirements: on the
coarsest triangulation every gated configuration is reliable and five
of the six plain networks of depth one are not, whereas on the finest
four of those same plain networks are reliable and five of the six
gated configurations are not, so that the property protecting a network
at one extreme is associated with its failure at the other. Only two
configurations survive both, the baseline and the plain network
\texttt{W32-D1}, and the latter fails at level~$2$, where its width is
insufficient. The three obstacles are thus independent, and the
baseline alone clears all of them.

\subsection{Interpretation}\label{sec5.2}

The two levels at which the configurations differ are precisely those
at which the network must extrapolate, and to a comparable degree,
$51.0\,\%$ of the cells on the coarsest triangulation and $64.9\,\%$ on
the finest presenting a feature value outside the interval spanned by
the training data. That the architecture should matter there and
nowhere else is therefore not surprising; what requires explanation is
that the two levels make opposite demands. We offer the following as a
conjecture. Each gate multiplies the encoded representation by a
bounded, componentwise mask and can therefore only attenuate it, which
restricts the excursion of the predicted parameter when the input
features leave the region seen in training --- protective where the
failure mode is an excessive response, harmful where the correct
response is a large one.

The activation at the output heads admits a more definite
interpretation. A sigmoid confines the output to a bounded interval and
a linear activation does not, so \texttt{W128-D1-G3A} and
\texttt{W128-D1-G3A-L} compare a bounded with an unbounded predictor.
They are almost indistinguishable at both out-of-range levels and
differ only at level~$2$, where the bounded variant attains
$2.5\cdot 10^{-5}$ against $4.97\cdot 10^{-3}$. Since no cell of that
triangulation lies outside the training range, the benefit of the
bounded output is not an extrapolation effect at all; the bound appears
to act as a regularizer, though a single pair cannot settle the point.

The failures at level~$5$ point the same way. Seven configurations
differing in depth, in the number of gates, in the auxiliary head, in
the dropout and in the output activation produce errors within a factor
of two of one another, and all seven have an encoder of width $128$.
Architectures differing in this many respects do not arrive at a common
value independently, and we read the band as a limit imposed on
width-$128$ networks by the feature map \eqref{eq:xiint} together with
the training distribution. On this reading the baseline escapes a
constraint that binds its competitors, and does so by virtue of its
width rather than of its components, which at width $128$ do not
suffice.

\subsection{Decomposition of the architectural gain}\label{sec5.4}

The baseline and the plain network of the same width and depth differ
in four respects at once: the attention gates, the auxiliary term in the training objective, the adaptive dropout, and the output activation. The
factors of $32$ and $17$ are therefore properties of the combination.
Two of the four can be isolated elsewhere in the design. A single
attention gate, comparing \texttt{W128-D2} with \texttt{W128-D2-G1},
improves the worst-case error from $4.30$ to $3.69\cdot 10^{-3}$, a
factor of $1.16$; the bounded output activation improves it from $4.97$
to $2.23\cdot 10^{-3}$, a factor of $2.2$. Regularization contributes
comparably, dropout at the base rate improving \texttt{W128-D2} from
$4.30$ to $2.32\cdot 10^{-3}$. None of the three exceeds a factor of
$2.2$, and the gating mechanism alone contributes least. Two cautions
attach: the first and third comparisons are of depth two whereas the
aggregate gain is obtained at depth one, and Section~\ref{sec4.3} shows
the gated construction to depend strongly on depth; and the
constituents cannot be assumed independent, so the factors may not be
combined. The auxiliary term and the adaptive dropout cannot be
isolated at all here, since neither occurs without the gates, so the
gain may reside in an interaction among the four or be carried by one
of these two.

\subsection{The price of reliability}\label{sec5.5}

The configuration recommended by these experiments is the most
expensive of the seventeen, so the case for it is a trade-off and not a
domination. Its parameters exceed those of the plain network of the
same width and depth by a factor of $2.0$, and at evaluation time, the
auxiliary head being used only during training, by a factor of $1.49$;
against this stands a reduction of the worst-case error by a factor of
$32$, with no intermediate configuration offering an intermediate
compromise. The comparison with \texttt{W512-D1} is more telling still:
the two are of essentially the same size, $133\,762$ parameters against
$134\,658$, and differ in worst-case error by four orders of magnitude,
so that the same budget spent on a wider encoder rather than on the
components purchases nothing. The networks are trained once and the
evaluation cost is negligible beside the assembly and solution of
\eqref{eq:supg}, and beside the optimization the whole approach is
designed to avoid, so an increase in the size of a network with fewer
than $10^{5}$ parameters is not a serious consideration. The plain
network of width $256$ would be the natural choice where the input data
lie within the training range or below it.

\section{Conclusion}\label{sec7}

The architecture of \cite{KP26-1} was compared with sixteen
alternatives on the Hemker problem over a sequence of six unstructured
triangulations. Within the range of feature values seen during training
the choice proved immaterial, seven configurations attaining the same
error to within a factor of $1.2$; it is decided instead by the two
levels outside that range, where the seventeen are separated by four
orders of magnitude. The justification may be stated as a chain.
Capacity alone does not suffice: among plain networks of depth one the
width $256$ is the best choice, and the width $512$, of essentially the
same size as the baseline, is worse by a factor of nearly $400$. Nor is size the reason: the same components at width $512$ give four
times the baseline's parameters and a worst-case error $267$ times
larger. At
fixed width and depth the attention gates, the auxiliary supervision,
the adaptive dropout and the bounded output activation together reduce
the worst-case error by a factor of $32$ at width $256$ and of $17$ at
width $128$. The gain is confined to a single encoder layer, the same
construction at depth two being worse than the ungated network of equal
width by more than an order of magnitude. And the coarsest and the
finest triangulation impose opposite requirements, which the resulting
configuration is alone among the seventeen in meeting.
The restrictions of the present study are deliberate. Spurious
oscillations are the defect the approach of \cite{KP26,KP26-1} is
designed to remove, so their size is the quantity by which a choice of
architecture for that approach should be judged; the Hemker problem is
the most demanding of the benchmarks considered there, and $P_1$
elements are those for which the approach is formulated. The study is
nevertheless only an initial step, and other quality measures, in
particular the smearing of the layers, other elements and other
problems will be considered in future work.

{\small

\adresa
\small
\begin{enumerate}

   \item \textbf{Manoj Prakash:} Department of Numerical Mathematics, Faculty of
Mathematics and Physics, Charles University, Sokolovsk\'a 83, 186 75
Prague 8, Czech Republic, e-mail: manoj@karlin.mff.cuni.cz
\end{enumerate}

\end{document}